\documentclass[11pt]{amsart}
\usepackage{amsmath,amssymb,amsthm,mathtools,enumerate}
\usepackage[margin=1.08in]{geometry}
\usepackage{microtype,needspace}
\usepackage{comment}

\usepackage[colorlinks=true,linkcolor=blue,citecolor=blue,urlcolor=blue,pagebackref=true]{hyperref}
\usepackage[capitalise,nameinlink]{cleveref}
\crefname{Thm}{Theorem}{Theorems}
\crefname{Lem}{Lemma}{Lemmas}
\crefname{Prop}{Proposition}{Propositions}
\crefname{Cor}{Corollary}{Corollaries}
\crefname{Rem}{Remark}{Remarks}
\crefname{thmIntr}{Theorem}{Theorems}
\crefname{equation}{}{}
\creflabelformat{equation}{#2(#1)#3}

\renewcommand{\P}{\mathbb P}
\newcommand{\A}{\mathbb A}
\newcommand{\C}{\mathbb C}

\newcommand{\E}{\mathcal E}
\newcommand{\Gr}{\operatorname{Gr}}
\newcommand{\codim}{\operatorname{codim}}

\newcommand{\Sym}{\operatorname{Sym}}
\newcommand{\Hom}{\operatorname{Hom}}

\newcommand{\im}{\operatorname{Im}}

\newcommand{\SA}{\mathcal{SA}}
\newcommand{\Gm}{\mathbf G_m}
\newcommand{\cM}{\mathcal M}

\newcommand{\cT}{\mathcal T}

\newcommand{\PGL}{\operatorname{PGL}}
\newcommand{\Sp}{\operatorname{Sp}}

\newcommand{\SL}{\operatorname{SL}}
\newcommand{\GL}{\operatorname{GL}}
\newcommand{\Fl}{\operatorname{Fl}}

\newtheorem{Thm}{Theorem}[section]
\newtheorem{Prop}[Thm]{Proposition}
\newtheorem{Lem}[Thm]{Lemma}
\newtheorem{Cor}[Thm]{Corollary}

\theoremstyle{definition}

\newtheorem{Rem}[Thm]{Remark}

\newtheorem{thmIntr}{Theorem}

\DeclareMathOperator{\Spin}{Spin}
\DeclareMathOperator{\SO}{SO}
\DeclareMathOperator{\PO}{PO}
\DeclareMathOperator{\PSp}{PSp}

\DeclareMathOperator{\Mat}{Mat}
\DeclareMathOperator{\Alt}{Alt}
\DeclareMathOperator{\OG}{OGr}

\DeclareMathOperator{\diag}{diag}
\newcommand{\bir}{\mathrel{\sim_{\mathrm{bir}}}}
\newcommand{\stbir}{\mathrel{\sim_{\mathrm{st}}}}

\title[Stable rationality of moduli of curves]
{The moduli of curves is stably rational for $g\leq 10$}
\author[\'Angel David R\'ios Ortiz]{\'Angel David R\'ios Ortiz}
\address{Instituto de Matem\'aticas,
Universidad Nacional Aut\'onoma de M\'exico,\newline
Unidad Cuernavaca,
Av. Universidad s/n,
Col. Lomas de Chamilpa,
62210 Cuernavaca,
Morelos,
M\'exico}
\email{david.rios@im.unam.mx}
\date{}
\hypersetup{
  pdftitle={The moduli of curves is stably rational for g <= 10},
  pdfauthor={\'Angel David R\'ios Ortiz},
  pdfsubject={Stable rationality of moduli spaces of curves},
  pdfkeywords={moduli of curves, stable rationality, self-associated points}
}
\begin{document}
\raggedbottom

\begin{abstract}
We prove that the moduli space of complex curves of genus $g$ is stably rational for $g\leq10$, extending the theorem of Koll\'ar and Schreyer for $g\leq6$.
\end{abstract}
\maketitle

\section{Introduction}

Let $\cM_g$ be the coarse moduli space of curves of genus $g$ over $\C$. A variety $Y$ is \emph{stably rational} if $Y\times\P^k$ is rational for some $k\geq0$. Koll\'ar and Schreyer proved that $\cM_g$ is stably rational for $g\leq6$ \cite{KollarSchreyer1984}. We extend this conclusion to genus $10$. 

To show this, our main geometric inputs are Mukai models in genera $7$ and $9$, and the reconstruction theorems for self-associated configurations \cite[Theorems~A and~C]{RiosOrtizReconstruction} in genera $8$ and $10$. Our main result is the following.

\begin{thmIntr}\label{thm:main}
The moduli space $\cM_g$ is stably rational for $0\leq g\leq10$. More precisely, for $g=7,8,9,10$, respectively, the varieties
\[
\cM_7\times\P^{116},\quad
\cM_8\times\P^{56},\quad
\cM_9\times\P^{46},\quad
\cM_{10}\times\P^{99}
\]
are rational.
\end{thmIntr}

Our proof has two parts. We first prove stable rationality in genera $7$ and $9$ via Mukai models. In genus $7$ we use Reichstein--Scavia \cite{ReichsteinScavia2020}, while in genus $9$ we use the specialness (in the sense of Serre) of the symplectic group. Secondly, we show a general invariant-theoretic result on self-associated configurations, and then apply the reconstruction theorems to obtain the genus $8$ and $10$ bounds. To the author's knowledge, there exists no Mukai model for genus $10$ curves, hence our reconstruction theorem is necessary in this case. 

\subsection*{Self-associated configurations}

Let $\SA_n$ be the moduli space of unordered self-associated configurations of $2n+2$ points in $\P^n$. Dolgachev and Ortland proved that the moduli space of ordered self-associated configurations is rational \cite{DolgachevOrtland1988}. Passing to unordered configurations is much subtler. Eisenbud and Popescu recover the rationality of the ordered space in \cite[Corollary~8.4]{EisenbudPopescu2000}, but obtain only unirationality for the unordered moduli space, and ask explicitly if it is always rational \cite[Remark~8.5]{EisenbudPopescu2000}.

The following theorem gives a partial answer to their question in the stable birational category. In particular, it proves stable rationality of $\SA_{r-1}$ whenever $16\nmid r$, and when $4\nmid r$ it gives a explicit rational stabilization.

\begin{thmIntr}\label{thm:sa-intro}
Let $n\geq2$ and set $r=n+1$. There is a birational equivalence
\begin{equation}\label{eq:sa-intro}
\SA_n\times\A^{r(r+1)}
\bir\Mat_r^{\oplus2}/\PO_r,
\end{equation}
where $\PO_r=\mathrm O_r/\{\pm I_r\}$ acts by simultaneous
conjugation. Consequently:
\begin{enumerate}[(i)]
\item if $4\nmid r$, then $\SA_n\times\P^{r(r+1)}$ is rational.
\item if $16\nmid r$, then $\SA_n$ is stably rational.
\end{enumerate}
\end{thmIntr}

To show this, we use Saltman's results \cite{Saltman2002}  together with Beneish's stable-rationality theorem \cite{Beneish2005}. The main observation is the birational equivalence
\begin{equation}\label{eq:sa-symmetric-intro}
\SA_{r-1}\times\A^{2r}\bir\Sym_r^{\oplus2}/\PO_r.
\end{equation}

The reconstruction theorems
\cite[Theorems~A and~C]{RiosOrtizReconstruction} give
$\cM_8\bir\SA_6$ using Mukai's orthogonal linear section and a birational map
\begin{equation}\label{eq:reconstruction-input}
\eta_{10}:\P(\E_{10})\dashrightarrow\SA_8,
\end{equation}
where $\E_{10}$ is the Hodge bundle on  $\cM_{10}$. Thus $\SA_8\bir\cM_{10}\times\P^9$. If we take $r=7,9$ in \cref{thm:sa-intro}, then we get the genus $8$ and $10$ cases of \cref{thm:main}.

\subsection*{Conventions}
All varieties and algebraic groups are over $\C$. We write $\A^m$ for the affine space of dimension $m$ over $\C$ and $\C^m$ when emphasizing its vector-space structure. We write $\bir$  for birational equivalence and $\stbir$ for stable birational equivalence. Quotients denote rational quotients, or geometric quotients after restriction to suitable dense invariant open subsets. The space $\P(V)$ parametrizes lines in $V$. Thus $\P(H^0(C,K_C))$ parametrizes hyperplanes in the canonical space $\P(H^0(C,K_C)^\vee)$. The notation $\Mat_r$, $\Sym_r$, and $\Alt_r$ denotes all, symmetric, and skew-symmetric $r\times r$ matrices, respectively.

\subsection*{AI disclosure}
ChatGPT (OpenAI) was used for language editing, organization, bibliographic assistance, and mathematical discussion. The author takes responsibility for all mathematical statements, proofs, references, and the final manuscript.
\subsection*{Acknowledgements}
The author is deeply grateful to Michelle Vences for her support during these changing times, to be, to stay, to believe. And to Stefano Mereta and Inti Cruz for their timeless, unchanging conversations.

\section{Preliminaries}
\label{sec:framework}
We recall the birational tools needed to study the quotients given by Mukai models and self-associated point configurations. All quotients are understood as rational quotients in the sense of Rosenlicht, that is, $X/G$ is determined birationally by $\C(X)^G$.

\subsection{Birational quotients}
Recall that an action of an algebraic group $G$ on an irreducible variety $X$ is \emph{generically free} if the stabilizer of a general geometric point is trivial. We will use the classifying space $BG$ only up to stable birational equivalence. More precisely, fix a finite-dimensional generically free representation $V$ of $G$ and define
\[
[BG]_{\stbir}:=[V/G]_{\stbir}.
\]
The following result shows that this class is independent of the chosen representation.

\begin{Lem}\label[Lem]{lem:no-name}
Let $G$ act generically freely on an irreducible variety $Y$, and let $R$ be a $G$-representation of dimension $k$. Then
\[
(Y\times R)/G\bir (Y/G)\times\A^k.
\]
In particular, if $V$ and $R$ are generically free representations of $G$, then
\begin{equation}\label{eq:double-no-name}
(V/G)\times\A^{\dim R}\bir(R/G)\times\A^{\dim V}.
\end{equation}
\end{Lem}

\begin{proof}
Consider $Y\times R\to Y$, where the map is given as the projection to the first coordinate, as the trivial $G$-equivariant vector bundle of rank $k$. Since the action on $Y$ is generically free, the no-name lemma of \cite[Lemma~2.1]{ReichsteinVistoli2006} gives a $G$-equivariant birational isomorphism $Y\times R\bir Y\times\A^k$, where $G$ acts trivially on the second factor. Taking rational quotients yields $(Y\times R)/G\bir(Y/G)\times\A^k$ as we wanted to show. Applying this with $Y=V$ yields \cref{eq:double-no-name}.
\end{proof}

Thus $[BG]_{\stbir}$ is well defined and, by abuse of notation, we will  write $BG$ for this stable birational type. In what follows, when we say that $BG$ is stably rational, we refer to this stable birational class.

We will repeatedly use the following standard form of Hilbert's Theorem~90.

\begin{Lem}\label[Lem]{lem:hilbert90}
Let $K$ be a field. Then $H^1(K,\Gm)=1$ and, more generally, $H^1(K,\GL_m)=1$ for every $m\geq1$. Consequently, if $T\simeq\Gm^r$ is a split torus, then $H^1(K,T)=1$.
\end{Lem}

\begin{proof}
The first assertion is Hilbert's Theorem~90 and the second is its nonabelian form. See \cite{SerreGaloisCohomology}. The assertion for split tori follows by taking products.
\end{proof}

Recall an algebraic group is called \emph{special} in the sense of Serre \cite[\S4]{Serre1958} if all its torsors are Zariski locally trivial. In particular, a special group satisfies $H^1(K,G)=1$ for every field extension $K/\C$. 

\begin{Lem}\label[Lem]{lem:special}
Let $G$ be a connected rational algebraic group. Assume $G$ is special. If $V$ is a generically free representation of $G$, then $(V/G)\times\C^{\dim G}$ is rational. This applies to $\SL_m$, $\Sp_{2m}$, their products, and to any connected reductive group $G$ in the exact sequence
\[
1\longrightarrow G_0\longrightarrow G\longrightarrow T\longrightarrow1,
\]
where $T$ is a split torus and $G_0$ is a product of groups of the form $\SL_m$ and $\Sp_{2m}$.
\end{Lem}

\begin{proof}
By Rosenlicht's theorem there exists $U\subset V$ a dense $G$-invariant open subset on which the action is free and the quotient $\pi:U\to U/G$ is a $G$-torsor. Let $K=\C(U/G)$, since $G$ is special, then the generic torsor is trivial. Therefore $V\bir(V/G)\times G$. Since $G$ is rational, this gives $V\bir(V/G)\times\A^{\dim G}$, and therefore $(V/G)\times\A^{\dim G}$ is rational.

For the groups in the second paragraph, $\SL_m$ and $\Sp_{2m}$ are special by \cite[\S4.4]{Serre1958}, while split tori satisfy the required cohomological condition by \cref{lem:hilbert90}. Products and extensions are special by \cite[\S4.4, Lemma~6]{Serre1958}. Every connected reductive group over $\C$ is rational by its Bruhat big cell.
\end{proof}

\subsection{Frame manifolds}
With notation as before, let $U\subset\Hom(\C^d,V)$ be the open subset of injective maps, then $U/\GL_d=\Gr(d,V)$: a point of $U$ is just a $d$-dimensional subspace together with a choice of basis. If we instead take the quotient only by $\SL_d$ the determinant gives an additional parameter. The following lemma can be seen as a frame-manifold version of \cite[Proposition~5.4]{BohningBothmer2010} in our setup.

\begin{Lem}\label[Lem]{lem:stiefel}
Let $G$ be a connected semisimple group acting faithfully on $V$, and let $Z\simeq\mu_e$ be the subgroup of elements acting on $V$ by scalar multiplication, with $e\geq 1$. Write $\chi:Z\hookrightarrow\Gm$ for the corresponding scalar character. Suppose that $G/Z$ acts generically freely on $\Gr(d,V)$, where $1\leq d<\dim V$, and assume $\gcd(d,e)=1$.

Let $W=\Hom(\C^d,V)$ and $H=G\times\SL_d$, acting by $(g,a)\cdot f=\rho(g)fa^{-1}$. Then $H$ acts generically freely on $W$, and
\begin{equation}\label{eq:stiefel}
W/H\bir\bigl(\Gr(d,V)/(G/Z)\bigr)\times\Gm.
\end{equation}
Hence, if $BG$ is stably rational, then $\Gr(d,V)/G$ is stably rational.
\end{Lem}

\begin{proof}

Let $U\subset W$ be the open subset of injective maps, and suppose that $(g,a)\in G\times\SL_d$ fixes a general $f\in U$. Then $\rho(g)f=fa$. Since $a$ is invertible, this implies $\rho(g)(\im(f))=\im(f)$, therefore the class $[g]$ in $G/Z$ stabilizes the point $\im(f)\in\Gr(d,V)$. The projection $U\to\Gr(d,V)$ is surjective, hence the image of a general $f\in U$ is a general point of the Grassmannian. Since $G/Z$ acts generically free on $W$ by hypothesis and the image of $f$ is general, then its stabilizer is trivial, and therefore $g\in Z$.

By definition of the scalar character we get $\rho(g)=\chi(g)I_V$,  and since $\rho(g)f=fa$, then $\chi(g)f=fa$. Since $f$ is injective, it follows that $a=\chi(g)I_d$, and as $a\in\SL_d$, one has $\chi(g)^d=1$. Recall we have $g\in Z\simeq\mu_e$, hence $\chi(g)^e=1$. By hypothesis, $\gcd(d,e)=1$, therefore we must have $g=1$ and $a=I_d$. Thus $H$ acts generically freely on $W$.

To show \cref{eq:stiefel} we want to compare $W/H$ with the Grassmannian quotient. Consider $\Delta Z:=\{(z,\chi(z)I_d):z\in Z\}$, this is a subgroup of $Z$ that acts trivially on $W$. We define 
\[
F:=(G\times\GL_d)/\Delta Z. 
\]
Since $U/\GL_d=\Gr(d,V)$, forgetting basis gives $U/F\bir\Gr(d,V)/(G/Z)$. The same stabilizer calculation shows that the stabilizer of a general $f\in U$ under $G\times\GL_d$ is exactly $\Delta Z$, so $F$ acts generically freely on $U$.

The coprimality assumption yields an exact sequence
\begin{equation}\label{eq:coprime-exact}
1\longrightarrow H\longrightarrow F\xrightarrow{\;(\det a)^e\;}\Gm\longrightarrow1.
\end{equation}
Indeed, if $(\det a)^e=1$, then $\det a\in\mu_e$, and therefore there is a unique $z\in Z$ such that multiplication by $(z,\chi(z)I_d)$ produces a representative with determinant $1$. Thus the kernel is $H$. By hypothesis on coprimality, we have $\Delta Z\cap H=1$ and therefore the map $(\det a)^e$ is surjective.

It follows that $F/H\simeq\Gm$, hence the generic fiber of $U/H\dashrightarrow U/F$ is a $\Gm$-torsor. By \cref{lem:hilbert90} it is trivial over the function field of $U/F$, and hence $U/H\bir(U/F)\times\Gm$. Since $U$ is dense in $W$, this proves \cref{eq:stiefel}.

Finally, $B(\SL_d)$ is stably rational by \cref{lem:special}. Hence $B(G\times\SL_d)\stbir BG$ by \cite[Lemma~3.3(c)]{ReichsteinScavia2020}. Since $W$ is a generically free representation of $H=G\times\SL_d$, the quotient $W/H$ represents $BH$ and is therefore stably birational to $BG$. If $BG$ is stably rational, \cref{eq:stiefel} shows that $\Gr(d,V)/(G/Z)$ is stably rational. Since $Z$ acts trivially on the Grassmannian, then $\Gr(d,V)/G$ has the same rational quotient. The result follows.
\end{proof}

We finish with a reduction that that deals the case when one of the factors of a quotient is a homogeneous space. It simply says that, after choosing a point of the homogeneous space, one may replace the large group by the stabilizer of that point. This is a special case of the slice lemma
\cite[Theorem~3.1]{ColliotTheleneSansuc2007}.

\begin{Lem}\label[Lem]{lem:homogeneous}
Let $P\subset G$ be a closed subgroup and let $\pi:Y\to G/P$ be a $G$-equivariant morphism. If the fiber $F$ over the identity $[e]\in G/P$ is irreducible, then
\[
Y/G\bir F/P.
\]
In particular, for every $G$-variety $Z$ we have
\[
(Z\times G/P)/G\bir Z/P.
\]
\end{Lem}
\begin{proof}
Consider the map $\varphi:G\times F\dashrightarrow Y$ given by $(g,f)\mapsto g\cdot f$. The subgroup $P$ acts on $G\times F$ by $p\cdot(g,f)=(gp^{-1},p\cdot f)$, and $\varphi$ is constant on $P$-orbits, hence it induces
\[
\overline{\varphi}:G\times^P F\dashrightarrow Y.
\]
Let $y\in Y$ and choose $g\in G$ such that $[g]=\pi(y)$. Then $\pi(g^{-1}\cdot y)=[e]$, so $g^{-1}\cdot y\in F$. Any other representative of $[g]$ is of the form $gp^{-1}$ for some $p\in P$, and
\[
(gp^{-1},(gp^{-1})^{-1}\cdot y)
=(gp^{-1},p\cdot(g^{-1}\cdot y))
=p\cdot(g,g^{-1}\cdot y).
\]
Thus the fiber of $\varphi$ over $y$ is precisely the $P$-orbit of $(g,g^{-1}\cdot y)$. It follows that $\overline{\varphi}$ is dominant and generically one-to-one, therefore $Y\bir G\times^P F$.

The left $G$-action on $G\times F$ is given by $h\cdot(g,f)=(hg,f)$ and commutes with the $P$-action, so we may take the rational quotients in either order. Taking the quotient by $G$ first gives $F$ by projection to the second factor, and the induced $P$-action is the original action on $F$. If we take the rational quotient of $Y$ by the left $G$-action we therefore obtain
\[
Y/G\bir(G\times^P F)/G\bir F/P.
\]
For $Y=Z\times G/P$, the fiber over $[e]$ is $Z$, which proves the last assertion.
\end{proof}

\section{Mukai models}
\label{sec:mukai}

We now recall the Mukai descriptions of canonical curves that will be used later. Let $\Delta_+$ be a half-spin representation of $\Spin_{10}$. In genus $9$, let $E$ be a six-dimensional symplectic vector space and denote by $\wedge^3_0E$ the kernel of the contraction map $\wedge^3E\to E$.

For a general canonical curve of genus $7$, its Mukai model is obtained by choosing the linear span of the curve in $\P(\Delta_+)$. In genus $9$, it will be more convenient to parametrize the linear equations cutting out the span of the curve. Write $U=\wedge^3_0E$. If $\P(L)\subset\P(U)$ is the canonical span, then the linear forms vanishing on $L$ form a five-dimensional subspace $L^\circ\subset U^\vee$, called the annihilator of $L$. Conversely, these forms cut--out $\P(L)$ in $\P(U)$. The correspondence $L\mapsto L^\circ$ identifies $\Gr(9,U)$ with $\Gr(5,U^\vee)$, and this is $\Sp_6$-equivariant. In both genera, Mukai proves that the linear section representing a general curve is unique up to the action of the corresponding projective group \cite[Theorem~0.4 and \S5]{Mukai1995}, \cite[Theorems~A and~B]{Mukai2010}. We therefore obtain
\begin{align*}
\cM_7&\bir\Gr(7,\Delta_+)/\Spin_{10},\\
\cM_9&\bir\Gr(5,(\textstyle\wedge^3_0E)^\vee)/\Sp_6.
\end{align*}
To apply \cref{lem:stiefel}, we also need to identify the image of the corresponding automorphism groups and verify that their actions are indeed generically free.

\begin{Prop}\label[Prop]{prop:mukai-quotients}
For $g=7,9$, let
\[
(G_g,V_g,d_g)=
(\Spin_{10},\Delta_+,7),\quad
(\Sp_6,\wedge^3_0E,9),
\]
respectively. Let $Z_g$ be the center of $G_g$, so $Z_7\simeq\mu_4$ and $Z_9\simeq\mu_2$, and let $\overline{G_g}=G_g/Z_g$.

Then the map sending a linear section to its isomorphism class induces a birational map
\[
\Gr(d_g,V_g)/\overline{G_g}\dashrightarrow\mathcal M_g.
\]
Moreover, the action of $\overline{G_g}$ on $\Gr(d_g,V_g)$ is generically free.
\end{Prop}

\begin{proof}
Write $\rho_g:G_g\to\GL(V_g)$ for the corresponding representation. An element of $G_g$ acts trivially on $\P(V_g)$ if and only if it acts on $V_g$ by a scalar. Since $V_g$ is irreducible, every element of the center $Z_g$ acts by a scalar by Schur's lemma. Conversely, if $\rho_g(h)$ is scalar, then $\rho_g(hk)=\rho_g(kh)$ for every $k\in G_g$. Since $\rho_g$ is faithful, this gives $hk=kh$ for every $k\in G_g$, so $h\in Z_g$. Thus the image of $G_g$ in $\PGL(V_g)$ is naturally identified with $\overline{G_g}=G_g/Z_g$. In particular, $G_g$ and $\overline{G_g}$ have the same orbits on $\Gr(d_g,V_g)$, and the maps are birational from the Mukai descriptions above.

It remains to prove generic freeness. Let $k_7=4$ and $k_9=2$. By \cite[Theorem~3]{DedieuManivel2022}, the stabilizer in $\overline{G_g}$ of a general subspace $L\subset V_g$ is trivial whenever $\min\{\dim L,\codim L\}>k_g$. This property holds in our case. Thus the actions of $\overline{G_g}$ on the corresponding Grassmannians are generically free.
\end{proof}

We can now apply the Stiefel argument to the spin and symplectic models.

\begin{Thm}\label{thm:seven-nine}
The spaces $\cM_7$ and $\cM_9$ are stably rational.
\end{Thm}

\begin{proof}
We begin with genus $7$. Let $G=\Spin_{10}$, $V=\Delta_+$, and $d=7$. The center of $\Spin_{10}$ is $\mu_4$ and acts faithfully on $\Delta_+$ by scalars. By \cref{prop:mukai-quotients}, the group $\Spin_{10}/\mu_4$ acts generically freely on $\Gr(7,\Delta_+)$. Since $\gcd(7,4)=1$, \cref{lem:stiefel} applies. Setting $W_7=\Hom(\C^7,\Delta_+)$ and $H_7=\Spin_{10}\times\SL_7$, we obtain
\begin{equation}\label{eq:seven-torus}
W_7/H_7\bir\cM_7\times\A^1.
\end{equation}
Since $B(\Spin_{10})$ is stably rational by \cite[Theorem~1.1]{ReichsteinScavia2020}, the last assertion of \cref{lem:stiefel} gives the stable rationality of $\cM_7$.

For genus $9$, let $V=(\wedge^3_0E)^\vee$ and set $W_9=\Hom(\C^5,V)$ and $H_9=\Sp_6\times\SL_5$. Let $f\in W_9$ be a general injective map and write $L=\operatorname{im}(f)$. If $(g,a)\in H_9$ fixes $f$, then $gf=fa$, so $g$ preserves $L$. By \cref{prop:mukai-quotients} and the identification by annihilators, the stabilizer of $L$ in $\PSp_6$ is trivial. Hence $g=\pm I_6$. If $g=-I_6$, then $gf=-f$, since $-I_6$ acts by $-1$ on $V$. The injectivity of $f$ then gives $a=-I_5$, which is impossible because $\det(-I_5)=-1$. Thus $g=I_6$, and $fa=f$ gives $a=I_5$. This proves that $H_9$ acts generically freely on $W_9$.

Since $d=5$ is coprime to the order of the center of $\Sp_6$, \cref{lem:stiefel} gives
\[
W_9/H_9\bir\bigl(\Gr(5,V)/\PSp_6\bigr)\times\Gm
\bir\cM_9\times\A^1.
\]
Since $B(\Sp_6)$ is stably rational by \cite[Example~3.2]{ReichsteinScavia2020}, the last assertion of \cref{lem:stiefel} gives the stable rationality of $\cM_9$.
\end{proof}

We therefore get explicit stabilizations: Let $V_{10}$ be the natural ten-dimensional representation of $\Spin_{10}$. By \cite[Lemma~9.1 and Proposition~9.2, case $n=10$]{ReichsteinScavia2020}, $R_{10}=V_{10}^{\oplus5}\oplus\Delta_+$ is generically free of dimension $66$ and with a rational quotient by $\Spin_{10}$. Hence $Q_7=R_{10}\oplus\Mat_7$ is a generically free $H_7$-representation with rational quotient, where $\SL_7$ acts on $\Mat_7$ by left multiplication and its quotient is given by the determinant. Since $\dim Q_7=115$, \cref{eq:double-no-name,eq:seven-torus} give
\begin{equation}\label{eq:seven-bound}
\cM_7\times\P^{116}\quad\text{is rational}.
\end{equation}
In genus $9$ the effective frame group $G_9=(\Sp_6\times\GL_5)/\langle(-I_6,-I_5)\rangle$ acts generically freely on $W_9$ with $W_9/G_9\bir\cM_9$. The exact sequence
\begin{equation}\label{eq:nine-exact}
1\longrightarrow\Sp_6\times\SL_5\longrightarrow G_9
\xrightarrow{\ (\det a)^2\ }\Gm\longrightarrow1
\end{equation}
and \cref{lem:special} show that $G_9$ is special and rational.
Since $\dim G_9=46$, we obtain
\begin{equation}\label{eq:nine-bound}
\cM_9\times\P^{46}\quad\text{is rational}.
\end{equation}

The stability dimensions we get in this way are by no means optimal.

\begin{Rem}
In genus $8$ the representation $\wedge^2\C^6$ in Mukai's model \cite{Mukai1993} has kernel $\mu_2$ in $\SL_6$, so the Stiefel argument would require stable rationality of $BG$ for $G=\SL_6/\mu_2$. Reichstein--Scavia's open-orbit lemma \cite[Lemma~3.4]{ReichsteinScavia2020} does not apply directly to the $G$-action on $\Alt_6$, because the Pfaffian is a nonconstant invariant. To apply the lemma one would have to adjoin scalar multiplication by $\Gm$ and account for the full stabilizer $\PSp_6\times\mu_3$ of a nondegenerate form. This can be done but we prefer to use our reconstruction theorem \cite{RiosOrtizReconstruction} since it also produces explicit stabilizations.
\end{Rem}

\section{Self-associated configurations and orthogonal invariants}
\label{sec:sa}

We first recall the classical description of the moduli of self-associated points given by Eisenbud and Popescu \cite{EisenbudPopescu2000}. Set $r=n+1\geq3$ and let $\widetilde{\SA}_{n}^{\circ}$ denote the moduli space of ordered linearly general self-associated configurations of $2r$ distinct points in $\P^n$, modulo projective equivalence. We denote by $\Fl_r=\Fl(1,\ldots,r-1;\C^r)$ the complete flag variety of $\C^r$.

The symmetric group $S_r$ acts on $\C^r$ by permuting the standard basis vectors. This gives the usual action on $\Fl_r$. Namely, if $F_\bullet=(F_1\subset\cdots\subset F_{r-1})$ is a complete flag and $\tau\in S_r$, then $\tau F_\bullet$ is the flag whose $i$th subspace is $\tau(F_i)$. On the configuration space, the symmetric group $S_{2r}$ acts by relabeling the points:
\[
\sigma\cdot[p_1,\ldots,p_{2r}]
=[p_{\sigma^{-1}(1)},\ldots,p_{\sigma^{-1}(2r)}].
\]
Relabeling commutes with projective transformations, hence $\SA_n\bir\widetilde{\SA}_{n}^{\circ}/S_{2r}$.

\begin{Prop}[Eisenbud--Popescu]\label[Prop]{prop:EP-self-associated}
The variety $\widetilde{\SA}_{n}^{\circ}$ is isomorphic to a dense open subset of $\Fl_r$.
\end{Prop}

\begin{proof}
By \cite[Corollary~8.4]{EisenbudPopescu2000}, the moduli space of ordered arithmetically Gorenstein configurations of $2r$ distinct points in $\P^{r-1}$ whose first $r$ points span $\P^{r-1}$ is isomorphic to an open subset of $\Fl_r$. Linear general position is an open condition and implies that the first $r$ points span $\P^{r-1}$. On this locus, self-association is equivalent to being arithmetically Gorenstein by \cite[Theorem~7.3 and Corollary~7.4]{EisenbudPopescu2000}. Restriction of the identification to this locus yields the assertion.
\end{proof}

Let $\varphi:\widetilde{\SA}_{n}^{\circ}\xrightarrow{\sim}U\subset\Fl_r$ be the identification of \cref{prop:EP-self-associated}. We can now describe the action of $S_{2r}$ on flags. If $F_\bullet=\varphi([p_1,\ldots,p_{2r}])$, then
\[
\sigma\cdot F_\bullet
=\varphi([p_{\sigma^{-1}(1)},\ldots,p_{\sigma^{-1}(2r)}]).
\]
This defines an action on $U$ and hence a birational action on $\Fl_r$. Writing $\Fl_r/S_{2r}$ for the rational quotient under this action, we obtain
\begin{equation}\label{eq:SAFl}
    \SA_n\bir\Fl_r/S_{2r}.
\end{equation}

For the lemma below we will use the description of self-association in terms of quadrics. Let $A=(a_1\ \cdots\ a_{2r})$ be a matrix whose columns represent $2r$ points in linear general position in $\P^{r-1}$. By \cite[Corollary~7.4 and its proof]{EisenbudPopescu2000}, the configuration is self-associated if and only if the points fail to impose independent conditions on quadrics, while any $2r-1$ of them impose independent conditions. In matrix terms, this means that there is a relation
\[
\sum_{i=1}^{2r}\lambda_i a_i a_i^t=0,
\]
unique up to scalar, with every $\lambda_i$ nonzero. We use this criterion to describe the unordered moduli space as a quotient of an orthogonal Grassmannian.

\begin{Lem}\label[Lem]{lem:sa-orthogonal}
Assume $r\geq3$. Let $q$ be the standard nondegenerate symmetric form on $\C^{2r}$, let $G=\SO(q)$, let $X$ be one of the two connected components of $\OG(r,2r)$, and let $N\subset G$ be the subgroup of determinant-one signed permutation matrices. Then
\begin{equation}\label{eq:sa-orthogonal}
\SA_{r-1}\bir X/N.
\end{equation}
\end{Lem}

\begin{proof}
For a given self-associated configuration $(a_1\ \cdots\ a_{2r})$ as above one can replace each column $a_i$ by $\sqrt{\lambda_i}\,a_i$. The resulting matrix $A$ satisfies $AA^t=0$, so its row space is a maximal $q$-isotropic subspace of $\C^{2r}$. Changing the sign of one column interchanges the two components of $\OG(r,2r)$ and preserves the projective configuration. Therefore one can choose the row space to lie in $X$.

Conversely, a general point of $X$ is the row space of a matrix $A$ whose columns are in linear general position. Since $AA^t=0$, these columns give a self-associated configuration. A change of row basis acts on all columns by the same projective transformation, so this construction gives a dominant rational map $X\dashrightarrow\SA_{r-1}$. The map is invariant under $N$, since permutations reorder the points and sign changes preserve their projective classes.

It remains to identify the general fibers. Suppose that $A$ and $A'$ represent two general points of $X$ giving the same unordered configuration. Then $A'=hAPD$ where:
\begin{itemize}
    \item $h\in\GL_r$ is an invertible matrix,
    \item $P$ is a permutation matrix,
    \item $D=\diag(d_1,\ldots,d_{2r})$ is an invertible diagonal matrix.
\end{itemize}
Define $B=AP$. Since $BB^t=0$ and $A'A'^t=0$, we also have $BD^2B^t=0$. Thus $(1,\ldots,1)$ and $(d_1^2,\ldots,d_{2r}^2)$ give two relations for the columns of $B$. By uniqueness of the relation for the columns of $B$, there is a scalar $c\in\C^\times$ such that $d_i^2=c$ for every $i$. Set $\varepsilon_i=d_i/d_1$. Then $\varepsilon_i^2=1$, and we can write
\[
A'=(d_1h)AM,\qquad M=P\diag(\varepsilon_1,\ldots,\varepsilon_{2r}).
\]
Therefore $M$ is a signed permutation matrix. If $L$ and $L'$ are the row spaces of $A$ and $A'$, respectively, then $L'=LM$, since left multiplication by $d_1h\in\GL_r$ only changes the row basis.

We claim that $\det M=1$. Indeed, since $L$ and $L'$ lie in the same component of $\OG(r,2r)$, they lie in the same $\SO(q)$-orbit. Choose $s\in\SO(q)$ such that $Ls=L'$. Then $T=Ms^{-1}$ preserves $L$. The form $q$ identifies $\C^{2r}/L$ with $L^\vee$, since $L=L^\perp$. Under this identification, the action of $T$ on the quotient is dual to the inverse of its action on $L$. Hence
\[
\det T=\det(T|_L)\det(T|_L)^{-1}=1.
\]
As $\det s=1$, it follows that $\det M=1$ and therefore $M\in N$.

We have shown that two general points of $X$ with the same image in $\SA_{r-1}$ lie in the same $N$-orbit. The induced dominant rational map $X/N\dashrightarrow\SA_{r-1}$ is therefore generically injective, and hence birational.
\end{proof}
We now use this orthogonal model to replace the finite quotient by a quotient of a linear representation.

\begin{Prop}\label[Prop]{prop:sa-symmetric}
For $r\geq3$ there is a birational equivalence
\begin{equation}\label{eq:sa-symmetric}
\SA_{r-1}\times\A^{2r}\bir\Sym_r^{\oplus2}/\PO_r.
\end{equation}
\end{Prop}

\begin{proof}
Let $D\simeq\A^{2r}$ be the space of diagonal endomorphisms of $\C^{2r}$ and let $\cT$ be the vector space of $q$-self-adjoint endomorphisms for the standard quadratic form $q$. The kernel of the action of $G=\SO(q)$ on $X$ is its center $\{\pm I_{2r}\}$. Hence $\overline N:=N/\{\pm I_{2r}\}$ acts faithfully, and therefore generically freely, on $X$. Since $\{\pm I_{2r}\}$ also acts trivially on $D$, \cref{lem:no-name} and \cref{lem:sa-orthogonal} give
\[
\SA_{r-1}\times\A^{2r}\bir(X\times D)/N.
\]

We next compare this quotient with $(X\times\cT)/G$. Let $D^{\mathrm{reg}}\subset D$ and $\cT^{\mathrm{reg}}\subset\cT$ be the loci of endomorphisms with pairwise distinct eigenvalues. Every element of $\cT^{\mathrm{reg}}$ has mutually orthogonal one-dimensional eigenspaces. If one of these eigenspaces is isotropic, then it would lie in its own orthogonal complement together with \textit{all} the remaining eigenspaces, contradicting nondegeneracy of $q$. Therefore an eigenbasis may be chosen orthonormal and, after changing the sign of one vector if necessary, with determinant one. Two such diagonalizations differ precisely by an element of $N$. Therefore, conjugation induces a birational identification $\cT\bir G\times^N D$, and hence
\[
(X\times D)/N\bir(X\times\cT)/G.
\]

Fix a point of $X$ and let $P\subset G$ be its stabilizer. Since $X=G/P$, \cref{lem:homogeneous} gives $(X\times\cT)/G\bir\cT/P$. Hence we have reduced the problem to compute the quotient $\cT/P$.

Fix a hyperbolic basis adapted to the chosen point of $X$, so in this basis we have
\[
q=\begin{pmatrix}0&I_r\\ I_r&0\end{pmatrix},\qquad
T=\begin{pmatrix}B&C\\ D_0&B^t\end{pmatrix},
\qquad C=C^t,\quad D_0=D_0^t.
\]
The parabolic $P$ has Levi subgroup $\ell_a=\diag(a,a^{-t})$, with $a\in\GL_r$, and unipotent radical consisting of $u_K=\left(\begin{smallmatrix}I_r&K\\0&I_r\end{smallmatrix}\right)$ with $K^t=-K$. Under conjugation, $D_0$ is fixed by the unipotent radical and transforms under the Levi subgroup as $D_0\mapsto a^{-t}D_0a^{-1}$.

On the dense open subset $\det D_0\neq0$, projection to $D_0$ is therefore a $P$-equivariant map onto the homogeneous space of nondegenerate symmetric forms, $\Sym_r^\times\simeq\GL_r/\mathrm O_r$. By \cref{lem:homogeneous}, we further reduce to the fiber $D_0=I_r$, whose stabilizer is $\mathrm O_r\ltimes\Alt_r$.

On this fiber, conjugation by $u_K$ sends
\[
(B,C)\longmapsto\bigl(B+K,\ C+KB^t-BK-K^2\bigr).
\]
There is a unique choice $K=(B^t-B)/2$ for which $B+K$ is symmetric. Thus every orbit of the unipotent radical meets the slice $B=B^t$ in exactly one point. The construction is $\mathrm O_r$-equivariant, and on this slice the remaining $\mathrm O_r$-action is simultaneous orthogonal conjugation on the two symmetric matrices. Therefore $\cT/P\bir\Sym_r^{\oplus2}/\mathrm O_r$. Since the central subgroup $\{\pm I_r\}$ acts trivially on both symmetric matrices, this is the same rational quotient as $\Sym_r^{\oplus2}/\PO_r$. This shows \cref{eq:sa-symmetric}.
\end{proof}

This finally settles \cref{thm:sa-intro} given in the introduction.

\begin{proof}[Proof of \cref{thm:sa-intro}]
The $\PO_r$-action on $\Sym_r^{\oplus2}$ is generically free and the equivariant decomposition $\Mat_r=\Sym_r\oplus\Alt_r$ and \cref{lem:no-name} give
\[
\Mat_r^{\oplus2}/\PO_r
\bir(\Sym_r^{\oplus2}/\PO_r)\times\A^{r(r-1)}.
\]
\cref{prop:sa-symmetric} yields
\begin{equation}\label{eq:sa-final}
\SA_{r-1}\times\A^{r(r+1)}\bir\Mat_r^{\oplus2}/\PO_r.
\end{equation}

Write $r=2^a m$ with $m$ odd. Saltman proves that $\Mat_r^{\oplus2}/\PO_r$ is rational for $a=0,1$ and stably rational for $a=2$ \cite[Theorems~1.2, 4.2 and~5.1]{Saltman2002}, while Beneish proves stable rationality for $a=3$ \cite{Beneish2005}. Together with \cref{eq:sa-final}, this shows that $\SA_{r-1}\times\A^{r(r+1)}$ is rational whenever $4\nmid r$, and that $\SA_{r-1}$ is stably rational whenever $16\nmid r$.
\end{proof}

\begin{Cor}\label{eq:sa-eight-rational}
    $\SA_8\times\P^{90}$ is rational.
\end{Cor}
\begin{proof}
    Take $r=9$ in \cref{thm:sa-intro}.
\end{proof}

\begin{Cor}\label[Cor]{cor:eight-improved}
The varieties $\cM_8\times\P^{56}$ and $\cM_{10}\times\P^{99}$ are rational.
\end{Cor}

\begin{proof}
By \cite[Theorem~A]{RiosOrtizReconstruction}, $\cM_8\bir\SA_6$, so \cref{thm:sa-intro}(i) with $r=7$ gives the rationality of $\cM_8\times\P^{56}$. On the automorphism-free locus of $\cM_{10}$, the Hodge bundle $\E_{10}$ has rank ten, so generic triviality gives $\P(\E_{10})\bir\cM_{10}\times\P^9$. Then \cite[Theorem~C]{RiosOrtizReconstruction} gives a birational map $\eta_{10}:\P(\E_{10})\dashrightarrow\SA_8$. \cref{eq:sa-eight-rational} gives
\begin{equation}\label{eq:ten-bound}
\cM_{10}\times\P^{99}\bir\SA_8\times\P^{90} \bir\Mat_9^{\oplus2}/\PO_9,
\end{equation}
which is again rational by \cref{thm:sa-intro}(i).
\end{proof}

We now combine the preceding results with the known cases in low genus to complete the proof of \cref{thm:main}.

\begin{proof}[Proof of \cref{thm:main}]
For $g=7,9$, \cref{eq:seven-bound,eq:nine-bound} show that $\cM_7\times\P^{116}$ and $\cM_9\times\P^{46}$ are rational. For $g=8,10$, \cref{cor:eight-improved} shows that $\cM_8\times\P^{56}$ and $\cM_{10}\times\P^{99}$ are rational. This gives the asserted bounds and proves stable rationality in these four genera.

For $2\leq g\leq6$, stable rationality follows from \cite{KollarSchreyer1984}. Finally, $\cM_0$ is a point and $\cM_1$ is the affine $j$-line. Thus $\cM_g$ is stably rational for every $0\leq g\leq10$.
\end{proof}

\begin{Rem}
The techniques used in this paper also yield stable rationality results for certain moduli spaces of pointed curves. These applications will be treated elsewhere.
\end{Rem}

\bibliographystyle{alpha}
\bibliography{references}

@article{KollarSchreyer1984,
  author  = {Koll{\'a}r, J{\'a}nos and Schreyer, Frank-Olaf},
  title   = {The moduli of curves is stably rational for {$g\leq 6$}},
  journal = {Duke Mathematical Journal},
  volume  = {51},
  number  = {1},
  year    = {1984},
  pages   = {239--242},
  doi     = {10.1215/S0012-7094-84-05113-5}
}

@incollection{Mukai1993,
  author    = {Mukai, Shigeru},
  title     = {Curves and {Grassmannians}},
  booktitle = {Algebraic Geometry and Related Topics (Inchon, 1992)},
  series    = {Conference Proceedings and Lecture Notes in Algebraic Geometry},
  volume    = {I},
  publisher = {International Press},
  address   = {Cambridge, MA},
  year      = {1993},
  pages     = {19--40},
  url       = {https://www.kurims.kyoto-u.ac.jp/~mukai/paper/inha.pdf}
}

@article{Mukai1995,
  author  = {Mukai, Shigeru},
  title   = {Curves and symmetric spaces, {I}},
  journal = {American Journal of Mathematics},
  volume  = {117},
  number  = {6},
  year    = {1995},
  pages   = {1627--1644},
  doi     = {10.2307/2375032}
}

@article{Mukai2010,
  author  = {Mukai, Shigeru},
  title   = {Curves and symmetric spaces, {II}},
  journal = {Annals of Mathematics},
  series  = {2},
  volume  = {172},
  number  = {3},
  year    = {2010},
  pages   = {1539--1558},
  doi     = {10.4007/annals.2010.172.1539}
}

@article{DedieuManivel2022,
  author  = {Dedieu, Thomas and Manivel, Laurent},
  title   = {On the automorphisms of {Mukai} varieties},
  journal = {Mathematische Zeitschrift},
  volume  = {300},
  number  = {4},
  year    = {2022},
  pages   = {3577--3621},
  doi     = {10.1007/s00209-021-02965-7},
  note    = {With an appendix by Yuri Prokhorov},
  eprint  = {2105.08984},
  archivePrefix = {arXiv},
  primaryClass = {math.AG}
}

@article{ReichsteinScavia2020,
  author  = {Reichstein, Zinovy and Scavia, Federico},
  title   = {The {Noether} problem for spinor groups of small rank},
  journal = {Journal of Algebra},
  volume  = {548},
  year    = {2020},
  pages   = {134--152},
  doi     = {10.1016/j.jalgebra.2019.12.005},
  eprint  = {1906.03278},
  archivePrefix = {arXiv},
  primaryClass = {math.AG}
}

@article{Saltman2002,
  author  = {Saltman, David J.},
  title   = {Invariant fields of symplectic and orthogonal groups},
  journal = {Journal of Algebra},
  volume  = {258},
  number  = {2},
  year    = {2002},
  pages   = {507--534},
  doi     = {10.1016/S0021-8693(02)00640-3},
  eprint  = {math/0102226},
  archivePrefix = {arXiv}
}

@article{EisenbudPopescu2000,
  author  = {Eisenbud, David and Popescu, Sorin},
  title   = {The projective geometry of the {Gale} transform},
  journal = {Journal of Algebra},
  volume  = {230},
  number  = {1},
  year    = {2000},
  pages   = {127--173},
  doi     = {10.1006/jabr.1999.7940},
  eprint  = {math/9807127},
  archivePrefix = {arXiv}
}

@unpublished{RiosOrtizReconstruction,
  author = {R{\'i}os Ortiz, {\'A}ngel David},
  title  = {Canonical curves from self-associated points},
  year   = {2026},
  note   = {arXiv:2612.13979}
}

@article{Beneish2005,
  author  = {Beneish, Esther},
  title   = {Centers of generic algebras with involution},
  journal = {Journal of Algebra},
  volume  = {294},
  number  = {1},
  year    = {2005},
  pages   = {41--50},
  doi     = {10.1016/j.jalgebra.2005.08.029}
}

@incollection{ColliotTheleneSansuc2007,
  author    = {Colliot-Th{\'e}l{\`e}ne, Jean-Louis and Sansuc, Jean-Jacques},
  title     = {The rationality problem for fields of invariants under linear
               algebraic groups (with special regards to the {Brauer} group)},
  booktitle = {Algebraic Groups and Homogeneous Spaces},
  publisher = {Narosa Publishing House},
  address   = {New Delhi},
  year      = {2007},
  pages     = {113--186},
  eprint    = {math/0507154},
  archivePrefix = {arXiv},
  url       = {https://arxiv.org/abs/math/0507154}
}

@book{SerreGaloisCohomology,
  author    = {Serre, Jean-Pierre},
  title     = {Galois Cohomology},
  series    = {Springer Monographs in Mathematics},
  publisher = {Springer-Verlag},
  address   = {Berlin},
  year      = {2002}
}

@article{Serre1958,
  author    = {Serre, Jean-Pierre},
  title     = {Espaces fibr{\'e}s alg{\'e}briques},
  journal   = {S{\'e}minaire Claude Chevalley},
  volume    = {3},
  year      = {1958},
  pages     = {1--37},
  note      = {Expos{\'e} no.~1}
}

@article{ReichsteinVistoli2006,
  author  = {Reichstein, Zinovy and Vistoli, Angelo},
  title   = {Birational Isomorphisms between Twisted Group Actions},
  journal = {J. Lie Theory},
  volume  = {16},
  number  = {4},
  year    = {2006},
  pages   = {791--802}
}

@book{DolgachevOrtland1988,
  author    = {Dolgachev, Igor and Ortland, David},
  title     = {Point Sets in Projective Spaces and Theta Functions},
  series    = {Ast{\'e}risque},
  number    = {165},
  publisher = {Soci{\'e}t{\'e} Math{\'e}matique de France},
  year      = {1988},
  pages     = {1--222},
  mrnumber  = {1007155}
}

@article{BohningBothmer2010,
  author  = {B{\"o}hning, Christian and Graf von Bothmer, Hans-Christian},
  title   = {A {Clebsch--Gordan} formula for $\mathrm{SL}_3(\mathbb{C})$
             and applications to rationality},
  journal = {Adv. Math.},
  volume  = {224},
  number  = {1},
  year    = {2010},
  pages   = {246--259},
  doi     = {10.1016/j.aim.2009.11.006}
}
\end{document}